\documentclass[11pt]{article}
\usepackage[T1]{fontenc}
\usepackage{lmodern,microtype,amsmath,amssymb,amsthm,mathtools}
\usepackage[a4paper,margin=26mm]{geometry}
\usepackage{tikz,booktabs,tabularx,enumitem}
\usetikzlibrary{arrows.meta,positioning,calc,fit,backgrounds}
\usepackage[font=small,labelfont=bf]{caption}
\usepackage[hidelinks]{hyperref}
\hypersetup{pdftitle={A two-scale construction of universal graphs for spanning trees},
pdfauthor={Zhen He, Nika Salia, Casey Tompkins},
pdfsubject={Universal graphs for spanning trees},
pdfkeywords={universal graphs, spanning trees, fractional allocation, extremal graph theory}}
\newtheorem{theorem}{Theorem}
\newtheorem{lemma}[theorem]{Lemma}

\theoremstyle{remark}

\setlist[enumerate]{itemsep=3pt,topsep=5pt}
\title{Universal graphs for spanning trees}
\author{
Zhen He\thanks{School of Mathematics and Statistics, Beijing Jiaotong University, Beijing, China.} \and
Nika Salia\thanks{Theoretical Computer Science Department, Faculty of Mathematics and Computer Science, Jagiellonian University, Krak\'{o}w, Poland.} \and
Casey Tompkins
}
\date{}
\date{}
\begin{document}
\maketitle

\begin{abstract}
Chung and Graham asked for the minimum number $s(n)$ of edges in a graph
on $n$ vertices containing every tree on $n$ vertices as a subgraph.
We prove
\[
s(n)= (1+o(1)) \mkern1mu n\ln n.
\]

\end{abstract}
\medskip

\section{Introduction}

A graph is \emph{universal} for a family of graphs if it contains an
isomorphic copy of each member as a subgraph. We consider the family
of all trees on $n$ vertices and write
\[
 s(n)=\min\{e(G):|V(G)|=n,\ G\text{ contains every tree of order }n\}.
\]
The host has exactly $n$ vertices, so every tree is embedded as a spanning
subgraph.

Graphs with this property were studied by Nebesk\'y~\cite{nebesky} under
the name \emph{tree-complete graphs}. Chung and Graham~\cite{cg78}
introduced the problem of determining $s(n)$ and proved the lower bound
$s(n)\ge \frac12 n\ln n-O(n)$ by considering the degree sequence of a
universal graph. Their later recursive construction~\cite{cg83} gives
an upper bound of order $n\ln n$. Frati, Hoffmann and
T\'oth~\cite{fht} identified an error in the original proof. The corrected
bound is
$s(n)\le \frac{7}{2\ln2}n\ln n+O(n)$, as explained in detail by
Kaul, Kim, Kim and Wood~\cite{kkkw}.

Gy\H{o}ri, Li, Salia and Tompkins~\cite{glst} improved the lower bound to
\[
 s(n)\ge n\ln n-O(n).
\]
Their argument counts distinct edges forced by a sequence of star forests,
avoiding the factor of two lost when summing degrees. For an upper bound, Kim and Kim~\cite{kk} obtained
$s(n)\le \frac{14}{3\ln3}n\ln n+O(n)$, and Kaul, Kim, Kim and
Wood~\cite{kkkw} reduced the leading coefficient to $\frac{14}{5 \ln2}$.
Becker, Panagiotou and Pasch~\cite{bpp} proved
\[
 s(n)\le\frac{19}{6\ln3}n\ln n+O(n).
\]
Their construction uses repeated separations into three parts and a host
organized by a ternary tree. We determine the leading coefficient of $s(n)$.

\begin{theorem}\label{main}
There is an $n$-vertex graph with at most
\[
 n\ln n+O(n\ln\ln n)
\]
edges, containing every  tree of order $n$ as a spanning subgraph
\end{theorem}

Together with the lower bound of Gy\H{o}ri, Li, Salia and
Tompkins~\cite{glst}, Theorem~\ref{main} gives
$s(n)=(1+o(1))n\ln n$. In particular, we prove Conjecture~2 of Becker,
Panagiotou and Pasch~\cite{bpp}, which asserts that $s(n)/(n\ln n)$
has a limit, and show that the
limit is $1$.

For trees of bounded maximum degree, linear bounds on the number of edges were obtained by Bhatt, Chung, Leighton and Rosenberg~\cite{bclr}.  Their work also uses separators balanced in several colors, which
we use in Section~\ref{sec:cores}. Johannsen, Krivelevich and
Samotij~\cite{jks} gave expansion conditions guaranteeing universality for
spanning trees of bounded maximum degree. Montgomery~\cite{montgomery}
proved that a binomial random graph on $n$ vertices contains all such
trees with probability tending to one when its edge probability is a
sufficiently large constant multiple of $(\ln n)/n$, depending on the
degree bound.

Recent work has also addressed broader sparse graph classes.
Dujmovi\'c, Gavoille, Joret, Micek, Morin and Wood~\cite{dgjmmw}
proved that, for every fixed proper minor-closed class, there is a graph
with $n^{1+o(1)}$ vertices and edges containing every $n$-vertex member
of the class as an induced subgraph. Their theorem allows additional host
vertices, whereas $s(n)$ requires exactly $n$ vertices.

\subsection{Overview of the construction}

Caterpillars show that a graph containing every tree on $n$ vertices has,
for each $k$, at least $k$ vertices of degree about $n/k$. These large
degrees add up to about $n\sum_k1/k\approx n\ln n$. Our host shows that such
degrees essentially suffice. It has a small \emph{core} whose $i$th vertex
has about $n/i$ neighbours outside the core, and the remaining vertices are
divided into small \emph{parts}. Almost every edge joins the core to a part,
so each edge contributes to only one large degree.

To embed a tree, we remove a small set $S$ of vertices, leaving components
of polylogarithmic order, map $S$ into the core and place the components
in the parts. Ranked by the order of their components, the vertices
of $S$ need at most $n,n/2,n/3,\dots$ neighbours, which is what the core
provides. Three difficulties remain. The ranking depends on the tree, so
the core records ranks only approximately, and its edges to the parts must
work for every compatible order. Components must be placed whole, so the
parts come out slightly too large or too small. We correct this by moving a
few vertices between nearby parts, organized in groups so that the moves do
not affect the leading term. Finally, the moves cut a few edges of the
tree, and their endpoints are placed in small reserved sets with extra
edges.

Sections~\ref{sec:cores} and~\ref{sec:allocation} develop the tools, and
Sections~\ref{sec:construction}--\ref{sec:count} build the host, embed the
trees and count the edges.

\section{Separators and colored universal graphs}\label{sec:cores}

Throughout, $T$ is the target tree, the tree on $n$ vertices to be embedded, where $n$ is taken to be sufficiently large.
We remove from $T$ a set $S$ of vertices, the \emph{separator}. Deleting $S$
leaves the forest $T-S$, whose components we call simply
\emph{components}. An \emph{attachment} of a component $C$ is an edge of $T$
joining $C$ to $S$. We first find a separator of exactly $k$ vertices whose
removal leaves components of order at most $h$, each with at most two
attachments.  Put
\[
h=\lceil(\ln n)^{10}\rceil,\qquad
 k=\left\lceil\frac{2n}{h+1}\right\rceil.
 \]
We first find a separator of exactly $k$ vertices whose removal leaves
components of order at most $h$, each with at most two attachments.
\begin{lemma}\label{lem:separator}
Every tree $T$ on $n$ vertices has a separator set $S$ of $k$ vertices such that every component of
$T-S$ has at most $h$ vertices and one or two attachments, which in the
latter case go to distinct vertices of $S$. At most $k-1$ components have
two attachments.
\end{lemma}

\begin{proof}
We first cut $T$ greedily from the leaves upwards. Root $T$ at a vertex $r$,
and handle the vertices from the leaves up to $r$, each vertex after all of
its children. Every vertex $v$ collects a set $W(v)$, namely $v$ together
with everything passed up to it by its children. If $|W(v)|>h$, we select
$v$ and cut off $W(v)$, so $v$ passes nothing up. Otherwise $v$ passes $W(v)$
to its parent. Let $S_0$ be the set of selected vertices. A vertex is cut off
at most once, so the sets $W(v)$ with $v\in S_0$ are disjoint, and each has
more than $h$ vertices. Hence $|S_0|\le n/(h+1)$. Also $S_0\ne\emptyset$,
since otherwise $W(r)=V(T)$ and $r$ would be selected. If $C$ is a component
of $T-S_0$ and $c$ is its vertex nearest to $r$, then every vertex of $C$ is
passed up to $c$, and $c$ is not selected, so $|C|\le|W(c)|\le h$.

To bound the attachments, let $U$ be the smallest subtree of $T$ containing
$S_0$, and add to $S_0$ the vertices of degree at least three in $U$, giving
$S_1$. All leaves of $U$ lie in $S_0$, so $U$ has fewer than $|S_0|$
vertices of degree at least three, and $|S_1|\le2|S_0|\le2n/(h+1)\le k$.
Every vertex of $U-S_1$ has degree two in $U$, so each component of $U-S_1$
is a path joined to $S_1$ by exactly two edges of $U$. Let $C$ be a
component of $T-S_1$ with two attachments $xy$ and $x'y'$, where
$y,y'\in S_1$. Then $y\ne y'$, as $T$ has no cycle, and the path from $y$ to
$y'$ in $T$ runs through $C$ and lies in $U$. Hence every attachment of $C$
is an edge of $U$ leaving the path $C\cap U$, and $C$ has at most two
attachments. Moreover $|C|\le h$, as $C$ lies in a component of $T-S_0$.

Starting from $S=S_1$, while $|S|<k$, add to $S$ a vertex $x\notin S$ with a
neighbor in $S$, which exists as $k\le n$. Let $C$ be the component of $T-S$
containing $x$. One attachment of $C$ is incident with $x$, so each
component of $C-x$ has one edge to $x$ and at most one other attachment.
Thus every component still has at most $h$ vertices and at most two
attachments, and we end with $|S|=k$.

Every component has an attachment, as $T$ is connected, and the two
attachments of a component end at distinct vertices of $S$, as $T$ has no
cycle. Contract each component of $T-S$ to a single vertex and delete the
contracted vertices of degree one. Since the components are disjoint
subtrees, the result is a tree, namely $T[S]$ together with one vertex of
degree two for each of the $a$ components with two attachments. These $a$
vertices are pairwise nonadjacent, and the tree has $k+a-1$ edges, so
$2a\le k+a-1$, that is, $a\le k-1$.
\end{proof}

The separator $S$ must be embedded into the core, which is fixed before $T$
is known. Each vertex of $S$ should land on a core vertex whose edges to the
parts suit its demand, the total order of the components with one attachment
at it. We therefore rank the vertices of $S$ by their demands, group the
ranks into blocks of consecutive ranks and give each block a color. The core
must then contain $T[S]$ by an embedding that maps every vertex to a vertex
of the same color. Each component with two attachments is represented by an
auxiliary vertex joined to its two attachments. These vertices are ranked by
the orders of their components and colored by blocks in the same way. The
next lemma provides a sparse graph that contains every such colored forest.
The auxiliary vertices receive \emph{restricted} colors, for which the lemma
also bounds the degrees, and this keeps the cost of the components with two
attachments small.

\begin{lemma}\label{lem:colored}
Let $m_1,\dots,m_c$ be nonnegative integers with sum $m$, and call each
color $j\in[c]$ either restricted or unrestricted. Call a forest with $m_j$
vertices of color $j$ \emph{admissible} if its vertices of restricted colors
are pairwise nonadjacent and have degree at most two. Then there is a graph
$H$ with $m_j$ vertices of color $j$ and $O(c^2m\ln^2(m+1))$ edges that
contains every admissible forest by a color-preserving embedding. Moreover,
the vertices of restricted colors are pairwise nonadjacent in $H$, and each
has degree $O(c^2\ln^2(m+1))$.
\end{lemma}

\begin{proof}
For $m=0$ take the empty graph. We first prove the colored bisection
bound as in \cite[Section~2]{bclr}, and then adapt it so that
the separator contains only unrestricted vertices.

Let $F$ be a forest of order $u\ge1$ colored with $c$ colors, and let
$m_j$ be the number of vertices of color $j$. For any vertex set or
subgraph $X$, write $X_j$ for its set of vertices of color $j$.
We construct a separator $S$ and two sets $X,Y$ with no edge between
them, using coefficients to maintain the balance of every color.
Initially $S=X=Y=\varnothing$, every component of $F$ is active,
and every active component has coefficient $1/2$. We maintain
\begin{equation}\label{eq:color-invariant}
     |X_j|+\sum_{C\text{ active}}\alpha_C|C_j|
       +\sum_{v\in S_j}\alpha_v=m_j/2
 \qquad (1\le j\le c),
\end{equation}
where $0<\alpha_C<1$ for an active component and
$0\le\alpha_v\le1$ for a removed vertex. A component whose
coefficient becomes $1$ or $0$ is assigned permanently to $X$ or
$Y$, respectively. All components under consideration are
components of $F-S$.

If more than $c$ components are active, their color-count vectors
in $\mathbb R^c$ are linearly dependent. Vary their coefficients
along a nonzero linear dependence until at least one coefficient reaches
$0$ or $1$, keeping all coefficients in $[0,1]$. This preserves
every displayed identity. Assign the components whose coefficients
reach an endpoint and repeat until at most $c$ components are active.

In each active component remove a centroid, that is, a vertex whose
deletion leaves components of at most half its order. Such a vertex
exists: starting at any vertex of a tree, move into a component
containing more than half the vertices whenever one exists. After
crossing an edge, the component in the reverse direction contains
fewer than half the vertices, so no edge is crossed back. Since the
tree is finite, the procedure stops at a centroid. Save the old
component coefficient on the removed vertex and give that same
coefficient to every resulting component. The identities are
unchanged. Apply the linear-dependence procedure again.

Each round removes at most $c$ vertices, and the largest active
component has at most half its previous order. After at most
$1+\lceil\log_2u\rceil$ rounds there are no active components.
Thus $|S|=O(c\ln(u))$, and there is no edge between $X$ and $Y$.
For each color the invariant \eqref{eq:color-invariant} gives
$ |X_j|-|Y_j|=|S_j|-2\sum_{v\in S_j}\alpha_v$, thus
\[
\bigl||X_j|-|Y_j|\bigr|\le |S_j|.
\]
Move the excess vertices of each color from its larger side into
$S$. This doubles the size of $ | S | $ at most and leaves equal counts of every
color on the two sides.

Now suppose that the vertices of restricted colors are independent
and have degree at most two. Apply the preceding bisection and
write its separator as $A\mathbin{\dot\cup}B$, where $A$ consists
of restricted vertices and $B$ of unrestricted vertices. Retain
$B$ in the separator and also remove every vertex of $N_F(A)$.
Every vertex of $N_F(A)$ is unrestricted, and $|N_F(A)|\le2|A|$.
The vertices of $A$ are now isolated, so return them to the two
sides. For each restricted color $j$, distribute these returned
vertices so that the two sides contain $\lceil m_j/2\rceil$ and
$\lfloor m_j/2\rfloor$ vertices of that color. This is possible
because the two sides had equal counts before the vertices of $A$
were returned.

The additional deletions from the sides involved only unrestricted
vertices. For each unrestricted color, remove its excess from the
larger side to restore equality. The number removed in this last
step is at most $|N_F(A)\setminus B|$. Consequently the new
separator consists only of unrestricted vertices and has size at
most
\[
 |B|+2|N_F(A)\setminus B|\le |B|+4|A|
 =O(c\ln(u)).
\]
Its two residual sides have no edge between them. Their unrestricted
color counts are equal, and their restricted color counts have the
prescribed ceiling and floor values.

Call a colored forest \emph{admissible} if its
restricted vertices form an independent set and have degree at most two. Let
$Z$ have order $u\ge1$ and $u_j$ vertices of color $j$, and put
\[
\lambda=\lceil c_0c\ln(u+1)\rceil,
\]
where $c_0$ is an absolute constant such that $\lambda\ge8c(1+\lceil\log_2u\rceil)$
and $\lambda\ge c$ for every $u\ge1$.  Hence every
admissible forest of order $u$ has a separator as above with at most
$\lambda$ vertices.

For an unrestricted color $j$, let $a_j=u_j$ if $u_j\le\lambda+1$, and
otherwise let $a_j$ be the element of $\{\lambda,\lambda+1\}$ with the same
parity as $u_j$. For a restricted color $j$, let $a_j=0$. Thus $a_j\le u_j$,
and $a_j\equiv u_j\pmod2$ for every unrestricted color $j$. Choose
$K\subseteq Z$ with exactly $a_j$ vertices of each color $j$, make $K$ a
clique and join it to every vertex of $Z\setminus K$. If $K$ contains every
unrestricted vertex of $Z$, then $H(Z)$ consists of these edges only.
Otherwise, split $Z\setminus K$ into sets $Z'$ and $Z''$ as follows. For an
unrestricted color $j$, each of them receives $(u_j-a_j)/2$ vertices of color
$j$. For a restricted color $j$, the set $Z'$ receives $\lceil u_j/2\rceil$
and $Z''$ receives $\lfloor u_j/2\rfloor$ vertices of color $j$. Then $H(Z)$
consists of the clique on $K$, the edges between $K$ and $Z\setminus K$ and
the graphs $H(Z')$ and $H(Z'')$, where $H(\emptyset)$ is the empty graph.

If $Z$ is split, some unrestricted color has $u_j>\lambda+1$, so
$a_j\ge\lambda\ge c$ and $|K|\ge c$. The sets $Z'$ and $Z''$ have
$u-|K|\le u-c$ vertices in total, and $0\le|Z'|-|Z''|\le c$, since only
restricted colors contribute to this difference. Hence
$|Z'|,|Z''|\le u/2$.

\paragraph{Universality.}
We prove by induction on $|Z|$ that $H(Z)$ contains, by a color-preserving
bijection, every admissible forest $F$ with the color-class sizes of $Z$.
For $Z=V$ this is the universality asserted in the lemma.

Suppose first that $K$ contains every unrestricted vertex of $Z$. Map the
unrestricted vertices of $F$ onto $K$ and the restricted vertices onto
$Z\setminus K$, preserving colors. Every edge of $F$ has an unrestricted
end, which is mapped into $K$, and $K$ is a clique joined to all of $Z$.

Otherwise, take a separator $S$ of $F$ as above, with $|S|\le\lambda$, and
sides $X$ and $Y$. Here $S$ consists of unrestricted vertices, no edge joins
$X$ to $Y$, the sides contain equally many vertices of each unrestricted
color, and for each restricted color $j$, $X$ contains $\lceil u_j/2\rceil$
and $Y$ contains $\lfloor u_j/2\rfloor$ vertices of color $j$. For an
unrestricted color $j$, let $r_j=|S_j|$. Then $u_j-r_j$ is even, so
$r_j\equiv u_j\equiv a_j\pmod2$. If $u_j\le\lambda+1$, then
$a_j=u_j\ge r_j$; otherwise $a_j\ge\lambda\ge|S|\ge r_j$. Each side has
$(u_j-r_j)/2\ge(a_j-r_j)/2$ vertices of color $j$, because $a_j\le u_j$.
Move $(a_j-r_j)/2$ vertices of color $j$ from each side into $S$. Now $S$
has exactly $a_j$ vertices of each color $j$, no edge joins $X$ to $Y$, and
$X$ and $Y$ have exactly the color-class sizes of $Z'$ and $Z''$. Map $S$
onto $K$ preserving colors, and embed $F[X]$ into $H(Z')$ and $F[Y]$ into
$H(Z'')$ by the induction hypothesis. Edges of $F$ inside $S$ or between
$S$ and $X\cup Y$ are present because $K$ is a clique joined to all of $Z$.
Edges inside $X$ or inside $Y$ are present by induction, and no edge joins
$X$ to $Y$.

\paragraph{Number of edges.}
Put $V$ at depth $0$, and if $Z$ is at depth $d$, put $Z'$ and $Z''$ at
depth $d+1$. A set at depth $d$ has at most $m/2^d$ vertices, so there are
at most $1+\lfloor\log_2m\rfloor=O(\ln(m+1))$ depths. The sets at a fixed
depth are pairwise disjoint, so their orders sum to at most $m$.

Let $Z$ be such a set, of order $u\le m$. Its clique $K$ contains at most
$\lambda+1$ vertices of each unrestricted color and no restricted vertices,
so
\[
|K|\le c(\lambda+1)\le c\bigl(c_0c\ln(u+1)+2\bigr)=O\bigl(c^2\ln(m+1)\bigr).
\]
Every edge added at $Z$ lies in $K$ or joins $K$ to $Z\setminus K$, so it
has an end in $K$. Each vertex of $K$ has fewer than $u$ neighbors in $Z$,
so at most $|K|u=O\bigl(c^2u\ln(m+1)\bigr)$ edges are added at $Z$.
Summing over the sets at one depth gives $O\bigl(c^2m\ln(m+1)\bigr)$ edges,
and summing over the depths gives $e(H)=O\bigl(c^2m\ln^2(m+1)\bigr)$.

\paragraph{Restricted vertices.}
Restricted colors have $a_j=0$, so no restricted vertex lies in any clique
$K$. Every edge of $H$ is added at some set $Z$ and has an end in the clique
of $Z$. Hence every edge of $H$ has an unrestricted end, and the restricted
vertices are independent in $H$. A restricted vertex $v$ lies in at most one
set at each depth, and all its neighbors lie in the cliques of these sets.
Each clique has $O\bigl(c^2\ln(m+1)\bigr)$ vertices, and there are
$O(\ln(m+1))$ depths, so $v$ has degree $O\bigl(c^2\ln^2(m+1)\bigr)$.
\end{proof}

\section{Expanders and allocation graphs}
\label{sec:allocation}

When a tree is embedded, the components attached to a separator vertex are
placed in parts of the host, and the core vertex receiving the separator
vertex must be joined to every part that receives one of them. Each such
pair of a core vertex and a part costs edges of the host. In this section we fix, before the tree is known, a sparse set of such pairs
that suffices for every tree. We first allow components to be split between
parts, and then round so that each component lies in a single part.

We describe the problem by a bipartite graph. Its left vertices are the core
vertices, each with a \emph{demand}, and its right vertices are the parts,
or groups of parts, each with a \emph{capacity}. Its edges are the
\emph{permitted incidences}. A \emph{fractional allocation} assigns a
nonnegative amount to each edge, so that the amounts at each left vertex add
up to its demand and the amounts at each right vertex add up to at most its
capacity. By the max-flow min-cut theorem, such an allocation exists if and
only if \emph{Hall's condition} holds: every set of left vertices has total
demand at most the total capacity of its neighborhood.

Both the allocation and the later correction of part sizes use sparse graphs
in which every set of vertices has many neighbors. We obtain them as unions
of random perfect matchings.

\begin{lemma}\label{lem:exp}
For every integer $s\ge1$ the following hold.
\begin{enumerate}
\item[(i)] There is a bipartite graph $E_s$ with $s$ vertices in each class
and maximum degree at most $2000$ in which every set of $a$ vertices in one
class has at least $4a$ neighbors if $a\le s/16$, and at least
$s-(s-a)/4$ neighbors if $a>s/16$.
\item[(ii)] There is a graph $G_s$ on $s$ vertices with maximum degree at
most $d=4000$ in which every set $Y$ of vertices is joined to its complement
by at least $\tfrac34\min\{|Y|,s-|Y|\}$ edges.
\end{enumerate}
\end{lemma}
\begin{proof}
(i) For $s<16$, let $E_s$ be complete bipartite. Otherwise let $E_s$ be the
union of $d_0=2000$ independent uniform perfect matchings between the
classes, so its maximum degree is at most $d_0$. If a set $A$ of
$a\le s/16$ vertices in one class has fewer than $4a$ neighbors, then every
matching maps $A$ into one set of $4a$ vertices, and for a fixed such set
each matching does so with probability at most $(4a/s)^a$. By the union
bound and $\binom sk\le(es/k)^k$, this happens for a given $a$ with
probability at most
\[
2\binom sa\binom s{4a}\Bigl(\frac{4a}{s}\Bigr)^{d_0a}
\le2\bigl[e^5\,2^{12-2d_0}\bigr]^{a},
\]
and as $e^5<2^8$, the sum over $a$ is less than $1/2$. Similarly, two sets in
different classes, each with at least $s/16$ vertices, have no edge between
them with probability at most $(15/16)^{d_0s/16}$, since every matching must
map the first set outside the second. As there are at most $4^s$ pairs and
$(15/16)^{125}<e^{-7}$, this happens with probability at most
$\bigl(4(15/16)^{125}\bigr)^s<1/2$. Fix an outcome in which neither event
occurs. Then every set of $a\le s/16$ vertices in one class has at least
$4a$ neighbors. If $L$ is a set of $a>s/16$ vertices in one class and $R$ is
the set of vertices of the other class with no neighbor in $L$, then
$|R|<s/16$, so $R$ has at least $4|R|$ neighbors, all outside $L$. Hence
$|R|\le(s-a)/4$, and $L$ has at least $s-(s-a)/4$ neighbors.

(ii) Index both classes of $E_s$ by $[s]$. Let the vertex set of $G_s$ be $[s]$. Join distinct
$i,j\in[s]$ vertices of $G_s$ whenever $E_s$ joins the $i$th vertex of one class to the $j$th
of the other. Then $G_s$ has maximum degree at most $2d_0=4000$. Let $Y$ be
the smaller side of a cut, with $a=|Y|\le s/2$. By (i), $Y$ has at least
$\min\{4a,\,s-(s-a)/4\}$ neighbors in $E_s$, of which at most $a$ have
indices in $Y$. So at least $\min\{3a,\,3(s-a)/4\}\ge3a/4$ indices outside
$Y$ are adjacent to $Y$ in $G_s$, each giving a different edge of the cut.
\end{proof}
Throughout this section, let $\nu\ge q$ be powers of two with
$\nu=\Theta(n/\ln^{10}n)$ and $q=\Theta(\ln n)$, and let
$\kappa=\Theta(\nu)$. The parts are indexed by $[\nu]$ and partitioned into a
family $\mathcal A$ of $m=\nu/q$ groups of $q$ parts each. An
\emph{allocation graph} is a bipartite graph whose left vertices are indexed
by $[\kappa]$ in rank order and whose right vertices are the parts and the
groups. Its edges are the \emph{permitted incidences}, called \emph{part
incidences} or \emph{group incidences} according to their right end. A left
vertex may send mass to part $j$ only if it is adjacent to $j$ or to the
group containing $j$. Put $\eta=1/(16\ln n)$, and partition $[\kappa]$ into
intervals, the \emph{rank blocks}: each of the first $\lceil1/\eta\rceil$
indices forms a block by itself, and the block following $[p]$ has
$\lfloor\eta p\rfloor$ indices, or all remaining ones if fewer remain. A
permutation $\pi$ of $[\kappa]$ is \emph{block-preserving} if it maps each
rank block to itself, and then $P_t=\pi([t])$ is the \emph{prefix} of
length $t$.

\begin{lemma}\label{lem:alloc}
For all sufficiently large $n$, there is an allocation graph with at most
$m\ln m+O(m)$ group incidences and $O(\nu\ln\ln n+\kappa)$ part incidences
such that the following hold for every block-preserving permutation $\pi$.
\begin{enumerate}
\item[(i)] \textbf{Uniform prefixes.} For every $t\in[\kappa]$, mass $1/t$
at each vertex of $P_t$ can be sent so that every part receives exactly
$1/\nu$.
\item[(ii)] \textbf{General weights.} For all $w_1\ge\dots\ge w_\kappa\ge0$,
with $w_i$ placed at $\pi(i)$, there are amounts $f_{ij}\ge0$ sent from
$\pi(i)$ to part $j$ with
\[
 \sum_{j}f_{ij}=w_i\quad(i\in[\kappa]),\qquad
 \sum_{i}f_{ij}=\frac1\nu\sum_iw_i\quad(j\in[\nu]).
\]
\item[(iii)] \textbf{Few components per part.} If moreover, for some integer
$h\ge1$, every positive $w_i$ is an integer at most $h$, the amounts in (ii)
can be chosen with
\[
 \sum_{i:\,w_i>0}\frac{f_{ij}}{w_i}\le\frac{\kappa}{\nu}(1+\ln h)
 \qquad(j\in[\nu]).
\]
\end{enumerate}
\end{lemma}

\begin{proof}
We first use the expanders of Lemma~\ref{lem:exp} to build routing graphs.
To keep the two kinds of left vertices apart, we call the left vertices of
$E_s$ \emph{labels}; thus $E_s$ joins the labels in $[s]$ to $s$ right
vertices. Let $D$ be a set of $z$ \emph{destinations}, each with capacity
$1/z$; below, $D$ is either the set of reserve groups or the set of parts.
Let $s$ be a power of two dividing $z$, and divide $D$ into classes $D_y$ of
$z/s$ destinations, one for each right vertex $y$ of $E_s$. The left vertex
$i\in[\kappa]$ receives the label
\[
\sigma(i)=1+\bigl((i-1)\bmod s\bigr).
\]
Fix a set of \emph{participating} left vertices. The \emph{cyclic
routing graph} joins each participating left vertex $i$ to every destination
in $D_y$, for every neighbor $y$ of $\sigma(i)$ in $E_s$. Thus vertices with
the same label have the same neighbors. Since $E_s$ has maximum degree at
most $2000$, if at most $9s$ left vertices participate, the routing graph
has at most $9s\cdot2000\cdot z/s=O(z)$ incidences.

\smallskip\noindent\textbf{Routing claim.} \emph{Let $t\ge4s$, and suppose
that every vertex of $P_t$ participates. Let each $i\in P_t$ carry an amount
$\mu_i\in[1/(2t),2/t]$, with $\sum_{i\in P_t}\mu_i=1$. Then these amounts
can be sent along the cyclic routing graph so that every destination
receives exactly $1/z$.}
\smallskip

\emph{Proof of the routing claim.} We first locate $P_t$. If $t$ lies in a
singleton rank block, then $[t]$ is a union of rank blocks, so $P_t=[t]$;
put $p=b=t$. Otherwise $t$ lies in a rank block $[p+1,b]$ with
$b-p\le\eta p$. Since $\pi$ maps every rank block to itself, it maps $[p]$
and $[b]$ onto themselves. In both cases,
\[
[p]\subseteq P_t\subseteq[b],
\qquad
\frac{t}{1+\eta}\le p\le t\le b\le(1+\eta)t.
\]

Next we count labels. Because the labels repeat with period $s$, each label
occurs at least $\lfloor p/s\rfloor$ times in $[p]$ and at most
$\lceil b/s\rceil$ times in $[b]$, and hence between these two numbers of
times in $P_t$. Since $t/s\ge4$ and $\eta\le1/8$,
\[
\Bigl\lfloor\frac ps\Bigr\rfloor\ge\frac{t}{(1+\eta)s}-1\ge\frac{t}{2s},
\qquad
\Bigl\lceil\frac bs\Bigr\rceil\le\frac{(1+\eta)t}{s}+1\le\frac{2t}{s}.
\]
So every label occurs between $t/(2s)$ and $2t/s$ times in $P_t$.

Such an allocation exists if and only if \emph{Hall's condition} holds:
every set of left vertices has total demand at most the total capacity of
its neighborhood. 

The total amount equals the total capacity, $1$, so it suffices to show that
every set $W\subseteq P_t$ carries at most the capacity of its neighborhood;
then every destination is saturated. Let $X$ be the set of labels of the
vertices of $W$, and put $a=|X|$. The neighborhood of $W$ consists of the
classes $D_y$ with $y\in N_{E_s}(X)$, so its capacity is $|N_{E_s}(X)|/s$.

If $a\le s/16$, then $W$ has at most $a\cdot2t/s$ vertices, each carrying at
most $2/t$, so $W$ carries at most $4a/s$. By Lemma~\ref{lem:exp},
$|N_{E_s}(X)|\ge4a$, so this is at most the capacity of the neighborhood.

If $a>s/16$, then the vertices of $P_t$ whose labels lie outside $X$ are not
in $W$. There are at least $(s-a)\,t/(2s)$ of them, each carrying at least
$1/(2t)$, so together they carry at least $(s-a)/(4s)$. By
Lemma~\ref{lem:exp}, $|N_{E_s}(X)|\ge s-(s-a)/4$, so the neighborhood of $W$
has capacity at least $1-(s-a)/(4s)$, which is at least the amount carried
by $W$.

\paragraph{Short prefixes.}
Let $\rho$ be the largest power of two at most $m/(\ln n)$, and put
$\tau=\rho/16$. For large $n$, $\tau$ is a power of two and
$1\le\tau<\kappa$. Divide the $m$ groups into $m_0=m-\rho$ \emph{main
groups} and $\rho$ \emph{reserve groups}. Here we treat the prefixes with
$t\le\tau$. It is convenient to multiply all amounts by $m$: each vertex of
$P_t$ then sends $m/t$, and every group must receive exactly one unit,
which is finally split equally among its $q$ parts. Each main group
receives its unit from a single left vertex assigned to it, and the
remaining mass is sent to the reserve groups by the routing claim.

\emph{Nested equitable assignments.} Let $r_0$ be the right endpoint of the
rank block containing $\tau$. For every right endpoint $b\le r_0$ of a rank
block, we define an assignment of the main groups to the left vertices
$1,\dots,b$ that is \emph{equitable}: each of these vertices receives
$\lfloor m_0/b\rfloor$ or $\lceil m_0/b\rceil$ main groups. For $b=1$, all
main groups are assigned to vertex $1$. Now let $p<b$ be consecutive
endpoints. We obtain the assignment at $b$ from that at $p$ by moving groups
from the \emph{old} vertices $1,\dots,p$ to the \emph{new} vertices
$p+1,\dots,b$ only. For this it suffices to prescribe equitable counts at $b$
under which no old vertex gains a group; the surplus of the old vertices is
then exactly what the new vertices need. Put $e=\lfloor m_0/b\rfloor$. An
equitable assignment at $b$ gives $e+1$ groups to $m_0-be$ vertices and $e$
groups to the others, and every old vertex holds at least
$\lfloor m_0/p\rfloor\ge e$ groups. If $\lfloor m_0/p\rfloor>e$, every old
vertex holds at least $e+1$ groups, and any equitable counts will do.
Otherwise exactly $m_0-pe\ge m_0-be$ old vertices hold $e+1$ groups; we
prescribe $e+1$ to $m_0-be$ of them and $e$ to every other vertex. For each
group moved in this step, record its \emph{previous holder}, the old vertex
that held it at $p$.

A group incidence is included whenever a group is assigned to a vertex for
the first time. A vertex $i$ receives groups only at the first endpoint
$b\ge i$, and afterwards it only loses groups. Hence it has at most
$\lceil m_0/b\rceil\le m_0/i+1$ incidences with main groups. Since
$r_0\le(1+\eta)\tau+1<m$, the number of incidences with main groups is at
most
\[
 \sum_{i=1}^{r_0}\Bigl(\frac{m_0}{i}+1\Bigr)\le m_0(1+\ln r_0)+r_0
 \le m\ln m+O(m).
\]

\emph{Main groups for a fixed prefix.} Fix $t\le\tau$. If $t$ lies in a
singleton rank block, then $P_t=[t]$, and we use the assignment at the
endpoint $t$; put $p=b=t$. Otherwise $t$ lies in a rank block $[p+1,b]$, so
that $[p]\subseteq P_t\subseteq[b]$. Start from the assignment at $b$. The
new vertices in $P_t$ keep their groups, and the groups of every new vertex
outside $P_t$ return to their previous holders, which lie in
$[p]\subseteq P_t$. Every main group is now assigned to a vertex of $P_t$
incident with it. Let $c_i$ be the number of main groups assigned to
$i\in P_t$. A new vertex keeps its count at $b$, and an old vertex has at
least its count at $b$ and at most its count at $p$. Hence
\[
 \lfloor m_0/b\rfloor\le c_i\le\lceil m_0/p\rceil .
\]
As in the proof of the routing claim,
$t/(1+\eta)\le p\le t\le b\le(1+\eta)t$, so
\[
 |tc_i-m_0|\le\eta m_0+t\le\frac{3\rho}{16},
\]
where the last step uses $m_0\le m\le2(\ln n)\rho$, $\eta=1/(16(\ln n))$ and
$t\le\rho/16$.

\emph{Reserve groups.} After each vertex $i\in P_t$ has sent one unit to
each of its $c_i$ main groups, its remaining demand is $d_i=m/t-c_i$. These
demands sum to $m-m_0=\rho$. Since $td_i=\rho+(m_0-tc_i)$,
\[
 \frac{13}{16}\cdot\frac{\rho}{t}\le d_i\le\frac{19}{16}\cdot\frac{\rho}{t},
 \qquad\text{so}\qquad
 \frac1{2t}\le\frac{d_i}{\rho}\le\frac2t .
\]
These demands must fill the reserve groups, one unit each. For $t\le3$ we
have $P_t=[t]$; join the left vertices $1,2,3$ to every reserve group, and
spread each demand evenly over the reserve groups. For $4\le t\le\tau$, let
$s$ be the power of two with $4s\le t<8s$; then $1\le s\le\tau/4$, and $s$
divides $\rho$. For each power of two $s\le\tau/4$, put a cyclic routing
graph on the $\rho$ reserve groups, with the left vertices of index at most
$\min\{\kappa,9s\}$ participating. Every vertex of $P_t$ has index at most
$(1+\eta)t\le9s$, so it participates, and the amounts $d_i/\rho$ satisfy the
hypotheses of the routing claim. Hence the demands can be sent so that every
reserve group receives exactly one unit.

Every group has now received exactly one unit, and every vertex of $P_t$
has sent $m/t$. Dividing all amounts by $m$ and splitting the amount at each
group equally among its $q$ parts, every vertex of $P_t$ sends $1/t$, and
every part receives $1/(mq)=1/\nu$, as required.

Each routing graph on the reserve groups has at most
$9s\cdot2000\rho/s=O(\rho)$ incidences, and there are $O(\ln\rho)$ values of
$s$. Together with the $3\rho$ incidences used for $t\le3$, the reserve
groups account for $O(\rho\ln\rho)=O(m)$ group incidences, since
$\rho\le m/(\ln n)$ and $\ln\rho\le(\ln n)$.

\paragraph{Longer prefixes.}
Put cyclic routing graphs directly on the $\nu$ parts.
Use every power of two $s$ from $\tau/4$ through $\nu/2$,
again with left vertices up to $\min\{\kappa,9s\}$ participating.
The ranges $4s\le t\le8s$ cover $\tau\le t\le4\nu$.
Apply the cyclic-routing claim with mass $1/t$ at each vertex
of $P_t$. For $t\ge4\nu$, use a final routing graph with
$s=\nu$ and all $\kappa$ left vertices participating. It has
$O(\kappa)$ incidences.
Each of the other routing graphs has $O(\nu)$ incidences, and
there are
\[
 O(1+\ln(\nu/\tau))=O(\ln(\ln n))
\]
of them, since $\nu/\tau=O((\ln n)^2)$.
This proves the two incidence bounds and the assertion for
every permuted prefix.

\paragraph{General weights and fractional component counts.}
Put $w_{\kappa+1}=0$. For each $t$, multiply its unit prefix
allocation by $t(w_t-w_{t+1})$ and add the resulting allocations.
Left vertex $\pi(i)$ sends
$\sum_{t\ge i}(w_t-w_{t+1})=w_i$, and each part receives
\[
 \frac1{\nu}\sum_{t=1}^{\kappa}t(w_t-w_{t+1})
 =\frac1{\nu}\sum_{i=1}^{\kappa}w_i.
\]
Let $f_{ij}$ be the resulting amount from weight $w_i$ to
part $j$.

For the last assertion, suppose that every positive weight is an
integer at most $h$. Terms with $w_t=0$ can be discarded.
At step $t$, each participating weight is at least $w_t$.
Consequently, the contribution of this step to
$\sum_{i:w_i>0}f_{ij}/w_i$ in any fixed part $j$ is at most
\[
 \frac{t(w_t-w_{t+1})}{\nu w_t}.
\]
Summing and using $t\le\kappa$ gives
\[
 \sum_{i:w_i>0}\frac{f_{ij}}{w_i}
 \le \frac{\kappa}{\nu}
       \sum_{t:w_t>0}\frac{w_t-w_{t+1}}{w_t}
 \le \frac{\kappa}{\nu}\sum_{a=1}^{h}\frac1a
 \le \frac{\kappa}{\nu}(1+\ln h).
\]
For the middle inequality, sum $1/w_t\le1/a$ over the disjoint
integer intervals $w_{t+1}<a\le w_t$. This completes the proof.
\end{proof}

The allocation lemma gives exact fractional loads. The next lemma
rounds the components while controlling loads at both scales and the
number of components requiring two attachments. Its error bounds
do not depend on the number of parts in a group.

\begin{lemma}\label{lem:rounding}
Let $h,\nu$ be positive integers, let $J$ be a finite index set
and let $1\le s_j\le h$ for $j\in J$. Let $\mathcal A$ be a partition
of $[\nu]$, and let $J_2\subseteq J$. Suppose
$x_{ji}\ge0$ and $\sum_{i=1}^{\nu}x_{ji}=1$ for every $j\in J$.
There exist $y_{ji}\in\{0,1\}$, with $y_{ji}=0$ whenever $x_{ji}=0$
and $\sum_i y_{ji}=1$, such that
\begin{align*}
 \left|\sum_{j\in J}s_j(y_{ji}-x_{ji})\right|&\le6h
       &&(i\in[\nu]),\\
 \left|\sum_{i\in A}\sum_{j\in J}s_j(y_{ji}-x_{ji})\right|&\le6h
       &&(A\in\mathcal A),\\
 \left|\sum_{j\in J_2}(y_{ji}-x_{ji})\right|&\le6
       &&(i\in[\nu]).
\end{align*}
\end{lemma}
\begin{proof}
Keep every component equation $\sum_i x_{ji}=1$. Initially also
keep all part-load, group-load and part-count equations, with
their current real values as right-hand sides. Freeze every
integral variable, and never change a variable once it is frozen.

Suppose $f>0$ variables remain fractional. Any component equation
containing a fractional variable contains at least two, because
its sum is the integer one. Thus at most $f/2$ component equations
involve the fractional variables. Permanently drop any of the
other equations involving at most six fractional variables. Each
variable occurs in at most three of these additional equations:
one part load, one group load and, if $j\in J_2$, one part count.
Consequently at most $3f/7$ additional equations remain. Since
\[
 \frac f2+\frac{3f}{7}=\frac{13f}{14}<f,
\]
there is a nonzero perturbation of the fractional variables
preserving all retained equations. Move along it until another
variable reaches zero or one, keeping every variable in $[0,1]$.
Repeating this procedure terminates with an integral assignment.

An additional equation is exact until it is dropped. At that
moment at most six of its variables remain unfrozen, and each
can subsequently change by at most one. The coefficients are
bounded by $h$ for load equations and by one for count equations.
These are the three asserted error bounds. The frozen zeros
ensure that the assignment uses only previously permitted parts.
\end{proof}

\section{Construction of the host}\label{sec:construction}

\subsection{The core of the host graph}
Let $c_1=100(d+1)$, let $\nu$ be the largest power of two not exceeding
$(n-k)/(c_1h)$ and put $\beta=(n-k)/\nu$, the average order of a part.
Since $\nu\le(n-k)/(c_1h)<2\nu$, we have $c_1h\le\beta<2c_1h$.
Since $\nu\le(n-k)/(c_1h)<2\nu$, we have $c_1h\le\beta<2c_1h$. Prescribe part sizes
\begin{equation}\label{eq:part-sizes}
 \beta_i=\lfloor i\beta\rfloor-\lfloor(i-1)\beta\rfloor
       \qquad (i\in[\nu]).
\end{equation}
For $0\le a<b\le\nu$, the sum telescopes:
$\sum_{i=a+1}^{b}\beta_i=\lfloor b\beta\rfloor-\lfloor a\beta\rfloor$, which
differs from $(b-a)\beta$ by less than $1$. Thus any $b-a$ consecutive parts
have total size within $1$ of $(b-a)\beta$; in particular, each $\beta_i$ is
$\lfloor\beta\rfloor$ or $\lceil\beta\rceil$, and the sizes sum to
$\nu\beta=n-k$.
Also we have $\nu=\Theta(n/(\ln n)^{10})$ and $k=\Theta(\nu).$

Let $q$ be the largest power of two at most $\ln n$. For sufficiently
large $n$ we have $\nu\ge q$, so $m=\nu/q$ is an integer. Partition
$[\nu]$ into the $m$ consecutive groups
\[
 A_r=\{(r-1)q+1,\ldots,rq\}\quad(r\in[m]),
 \qquad \mathcal A=\{A_1,\ldots,A_m\}.
\]

Take two disjoint indexed vertex sets of sizes $k$ and $k-1$.
Partition each into the rank blocks of Lemma~\ref{lem:alloc}, with
$\eta=1/(16\ln n)$, and assign a distinct color to every block.
Designate the colors of the first set as unrestricted and those
of the second as restricted. The first set will receive the
separator vertices, and the second the auxiliary vertices.

There are $O(\ln n)$ singleton blocks and $O((\ln n)\ln k)=O((\ln n)^2)$
other blocks. Indeed, after the singleton range, a full block
following $a$ ranks has length $\lfloor\eta a\rfloor\ge\eta a/2$.
Lemma~\ref{lem:colored} supplies a colored host $H$ satisfying
\begin{equation}\label{eq:core-cost}
 e(H)=O(k(\ln n)^6),\qquad |N_H(v)|=O((\ln n)^6)
       \quad\text{for every restricted vertex }v.
\end{equation}
Write $S^*$ for its $k$ unrestricted vertices. Only $S^*$ and
the edges of $H[S^*]$ are retained in the final host. The
restricted vertices determine the second allocation graph;
their neighborhoods are subsets of $S^*$.

\subsection{The redistribution subgraph}
For each $A\in\mathcal A$, distinguish its first index
$p_A=\min A$. Put a graph from Lemma~\ref{lem:exp} on each
set $A$, and another such graph on the set
$\{p_A:A\in\mathcal A\}$. Let $X$ be their union on $[\nu]$.
Its maximum degree is at most $2d$. Every group has edges to
at most $d$ other groups, and every edge between two groups
joins their distinguished indices.

For each group $A\in\mathcal A$, call $p_A=\min A$
its \emph{distinguished index}. Place the graph on $s$ vertices from
Lemma~\ref{lem:exp} on each group $A$, with $s=q$, and on the set
$\{p_A:A\in\mathcal A\}$ of distinguished indices, with $s=m$; let $X$ be
the union of these graphs. Thus moves stay within a group, except moves
between the distinguished indices of different groups. Each index lies in
one group graph and in at most one further graph, so $X$ has maximum
degree at most $2d$. Every edge of $X$ between two groups joins their
distinguished indices, so each group is joined to at most $d$ other groups.

\subsection{Allocation subgraphs}
Add disjoint vertex sets $B_1,\ldots,B_\nu$ with
$|B_i|=\beta_i$. In each $B_i$, choose a fixed subset $R_i$ of size
\begin{equation}\label{eq:reserved}
 b=\left\lceil(2d+1)\left[
 2d(1+\lceil\log_2h\rceil)
 +2\left(\frac{k}{\nu}(1+\ln h)+6\right)\right]\right\rceil.
\end{equation}
Since $k/\nu=O(1)$, we have $b=O(\ln h)$, and
$b<\beta_i$ for every $i$ when $n$ is sufficiently large.

Use Lemma~\ref{lem:alloc} separately with the vertices of $S^*$
and with the $k-1$ restricted vertices of $H$ as the left classes.
Both applications use the same parts and groups. The rank blocks
are precisely the color classes already fixed in $H$.

The final graph contains $H[S^*]$ and the following edges.
\begin{enumerate}
\item If a separator vertex $u\in S^*$ is adjacent to part $i$
in its allocation graph, join $u$ to every vertex of every
$B_j$ with $j\in N_X[i]$. If it is adjacent to a group $A$, make
the same joins for $j\in N_X[A]$.
\item For an allocation incidence of a restricted vertex $v$
with a part $i$, join every vertex of $N_H(v)$ to all reserved
vertices in  sets $R_j$ with $j\in N_X[i]$. For an incidence
with a group $A$, make these joins for $j\in N_X[A]$.
\item For distinct indices $i,j$ at distance at most two in
$X$, join every vertex of $R_i$ to every vertex of $B_j$.
\item Make $R_i$ a clique and join it to every vertex of $B_i\setminus R_i$. On
$B_i\setminus R_i$, put a graph with the minimum number of edges among all
graphs on $\beta_i-b$ vertices containing every tree of order $\beta_i-b$;
by definition, it has $s(\beta_i-b)$ edges. Note that it will be bounded in Section~\ref{sec:count} without assuming
Theorem~\ref{main}.
\end{enumerate}

Repeated edges are included only once.  All choices depend only on $n$, and the host
has exactly $|S^*|+\sum_{i=1}^{\nu}|B_i|=k+\sum_{i=1}^{\nu}\beta_i=n$ vertices. The number of edges will be bounded in Section~\ref{sec:count}.

\section{A spanning embedding of every target tree}\label{sec:embedding}

Let $T$ be a tree of order $n$. We show that it embeds into the
fixed host graph of Section~\ref{sec:construction} for sufficiently large $n$.

Apply Lemma~\ref{lem:separator} to obtain a separator $S$ of order
$k$. Let $\mathcal C_1$ and $\mathcal C_2$ be the sets of components
of $T-S$ with one and two attachments, respectively. Replace every
member of $\mathcal C_2$ by an auxiliary vertex joined to its two
neighbors in $S$, and add isolated auxiliary vertices until their
total number is $k-1$.

Rank the vertices of $S$ by the total orders of their attached
components in $\mathcal C_1$, in nonincreasing order. Independently,
rank the auxiliary vertices by the orders of their represented
components, giving weight zero to the added isolated vertices.
Color each rank block with the corresponding color in $H$.
Lemma~\ref{lem:colored} embeds this colored auxiliary forest in
$H$. The image of $S$ is exactly $S^*$. On each of the two indexed
classes, the embedding induces a permutation within the prescribed
rank blocks.

Apply Lemma~\ref{lem:alloc} to the two demand vectors. For a
separator vertex of positive demand $w$, if its allocation sends
volume $f_i$ to part $i$, assign the fraction $f_i/w$ of each
component of $\mathcal C_1$ attached to it to part $i$. A positive auxiliary demand
represents a single component, so divide its allocated volume by
that component's order. Index all components by a set $J$, and
write $C_j$ for component $j$, $s_j=|C_j|\le h$ and $x_{ji}$ for
the resulting fraction assigned to part $i$. Then
\begin{equation}\label{eq:fractional-loads}
 \sum_i x_{ji}=1,\qquad
 \sum_j s_jx_{ji}=\beta=\frac{n-k}{\nu}.
\end{equation}
Let $J_2\subseteq J$ index $\mathcal C_2$. The last assertion of
Lemma~\ref{lem:alloc} gives, for every $i$,
\begin{equation}\label{eq:fractional-counts}
 \sum_{j\in J_2}x_{ji}\le\frac{k}{\nu}(1+\ln h).
\end{equation}
The numerator $k$ also bounds the number $k-1$ of auxiliary vertices.

Apply Lemma~\ref{lem:rounding}, using the partition $\mathcal A$
and the index set $J_2$. Each component is assigned wholly to a
permitted initial part. Its load differs from $\beta$ by at most
$6h$, each group load differs from $q\beta$ by at most $6h$, and
the number of components of $\mathcal C_2$ initially assigned to
any part is at most
\begin{equation}\label{eq:rounded-counts}
 \frac{k}{\nu}(1+\ln h)+6.
\end{equation}

Write $a_i$ for the load of part $i$ after the rounding, and define
\[
 \delta_i=a_i-\beta_i,\qquad
 \delta_A=\sum_{i\in A}\delta_i\quad(A\in\mathcal A).
\]
By \eqref{eq:part-sizes}, each $\beta_i$ is within $1$ of $\beta$, and the
sizes of the $q$ parts of a group sum to within $1$ of $q\beta$. With the two
load bounds,
\begin{equation}\label{eq:deviations}
 |\delta_i|<6h+1\le7h,\qquad |\delta_A|<6h+1\le7h,\qquad \sum_i\delta_i=0,
\end{equation}
the last since the loads and the prescribed sizes both sum to $n-k$.
These quantities are integers.

\subsection{Correcting all part sizes}
We correct the part sizes by flows; the \emph{divergence} at an index is its
net outflow. Between groups, prescribe divergence $\delta_A$ at each $p_A$ in
the graph on the distinguished indices. Within each group $A$, prescribe
$\delta_i$ at each $i\ne p_A$ and $\delta_{p_A}-\delta_A$ at $p_A$ in the
graph on $A$. Each problem has total divergence zero, the sum of the
solutions has divergence $\delta_i$ at every $i$, and by
\eqref{eq:deviations} all prescribed divergences are at most $14h$ in
absolute value.

These flow problems have integral solutions with at most $24h$ units on each
edge. Consider one of the graphs and a set $Y$ of its vertices, with
complement $\overline Y$. The prescribed divergences sum to zero, so their
sum over $Y$ equals minus their sum over $\overline Y$; since each has
absolute value at most $14h$, the sum over $Y$ has absolute value at most
$14h\min\{|Y|,|\overline Y|\}$. By Lemma~\ref{lem:exp}, at least
$\tfrac34\min\{|Y|,|\overline Y|\}$ edges join $Y$ to $\overline Y$, so with
capacity $24h$ on every edge the cut has capacity at least
$18h\min\{|Y|,|\overline Y|\}$.

Join a new source to every vertex of positive divergence and every vertex
of negative divergence to a new sink, with capacities equal to the absolute
values of the divergences. The bound above shows that every cut separating
the source from the sink has capacity at least the total positive
divergence. By the max-flow min-cut theorem, a maximum flow therefore
saturates all new edges, and by the integrality theorem it can be taken
integral. Its restriction to the graph has the prescribed divergences. We may assume that on
each edge the flow goes in one direction only.

Let $X$ be the union of these graphs, as in Section~5.2, and add the flows.
The result is an integral flow on $X$ with divergence exactly $\delta_i$ at
every index $i$ and at most $24h$ units on each edge. Since $X$ has maximum
degree at most $2d$, the total outflow at every index is at most $48hd$.

We move vertices accordingly: a unit of flow from $i$ to $j$ moves one
vertex from part $i$ to part $j$. Every part initially contains enough
vertices for its outflow. Indeed, $\beta_i\ge c_1h$ because $c_1h$ is an
integer, and $c_1=100(d+1)$, so
\[
 a_i\ge\beta_i-7h\ge(c_1-7)h\ge48hd .
\]
We realize the outgoing units of part $i$ by distinct vertices originally
assigned to part $i$; these vertices are chosen in Section~6.4. Vertices
that arrive in a part never move again. In particular, a distinguished part
that exchanges vertices both within its group and with other groups sends
its own vertices and keeps those it receives. Thus every vertex either stays
in its initial part or moves along one edge of $X$, and the final load of
part $i$ is $a_i-\delta_i=\beta_i$.

\subsection{Preserving edges after redistribution}
We now choose the moving vertices so that the edges of $T$ cut by the moves
have few endpoints; these endpoints will be placed in the reserved sets.
Order each component of $T-S$ recursively: list a centroid first, followed
by the components of the remaining forest, each ordered in the same way,
one after another. Call a vertex of an initial segment of this order
\emph{exposed} if it has a neighbor after the segment. Every initial segment
has at most $1+\lceil\log_2h\rceil$ exposed vertices. Indeed, after the
centroid, each component of the remaining forest lies entirely inside the
segment, entirely after it or is the unique component in which the segment
ends. Vertices of a component entirely inside the segment are not exposed,
since their neighbors lie in that component or are the centroid. So the
exposed vertices are the centroid and the exposed vertices of the partially
covered component, whose order is at most half the preceding order. Hence
each of the at most $1+\lceil\log_2h\rceil$ levels of the recursion
contributes at most one exposed vertex. Finally, concatenate these orders
over all components assigned to an initial part. Distinct components are
not adjacent, so every initial segment of the concatenated order again has
at most $1+\lceil\log_2h\rceil$ exposed vertices.

Divide this order into consecutive segments: one of each prescribed
outgoing size and one for the vertices that stay. At each of the
at most $2d$ cuts, mark every earlier vertex with a neighbor after
the cut. Every component edge between different segments has a
marked endpoint. A final part receives vertices from at most
$2d+1$ initial parts, and hence contains at most
\[
 2d(2d+1)(1+\lceil\log_2h\rceil)
\]
marked vertices. By \eqref{eq:rounded-counts}, it also contains at most
\[
 2(2d+1)\left(\frac{k}{\nu}(1+\ln h)+6\right)
\]
attachment endpoints of components in $\mathcal C_2$. Their union
therefore has size at most $b$, by \eqref{eq:reserved}.

Enlarge this union to exactly $b$ vertices in each final part and
map it bijectively to $R_i$. The remaining induced forest has
order $\beta_i-b$ and embeds into the universal graph on
$B_i\setminus R_i$. The clique on $R_i$ and its complete join to
the remainder supply every edge within the final part that has
a reserved endpoint.

It remains to check the edges of $T$ between different parts and between
the parts and the core. Consider first an edge of a component whose
endpoints finish in different final parts. Both endpoints began in the same
initial part, and each moved at most once along an edge of $X$, so their
final parts are at distance at most two in $X$. The two endpoints also lie
in different segments of the order of that initial part, so the earlier one
is marked and therefore occupies a reserved vertex. By item~3, this reserved
vertex is joined to every vertex of the other final part, so the edge is
present.

Next, let $C$ be a component in $\mathcal C_1$, attached to $s\in S$, and
let $x$ be its attachment endpoint. The initial part $i$ of $C$ is permitted
by an allocation incidence of the image of $s$, either with the part $i$ or
with the group $A\ni i$. The vertex $x$ stays in part $i$ or moves along one
edge of $X$, so its final part is indexed by $N_X[i]$, or by $N_X[A]$. By
item~1, the image of $s$ is joined to every vertex of such a part, so the
edge $sx$ is present.

Now let $C$ be a component in $\mathcal C_2$, attached to $s,s'\in S$, and
let $v$ be the image of its auxiliary vertex in $H$. Since the auxiliary
vertex is adjacent to $s$ and $s'$, the images of $s$ and $s'$ lie in
$N_H(v)$. The initial part of $C$ is permitted by an allocation incidence
of $v$, so as before both attachment endpoints finish in parts indexed by
$N_X[i]$, or by $N_X[A]$, where they occupy reserved vertices. By item~2,
every vertex of $N_H(v)$ is joined to these reserved vertices, so both
attachment edges are present; if the two endpoints coincide, both edges use
the same reserved vertex. Finally, the edges inside $S$ are present because
$T[S]$ was embedded into $H[S^*]$.

Every edge of $T$ lies inside $S$, inside a component or joins a component
to $S$, so all edges of $T$ are present. The embedding uses all $k$
vertices of $S^*$ and all $\beta_i$ vertices of each $B_i$, so it is
spanning.

\section{The edge count}\label{sec:count}

All implicit constants below are absolute. The parameters satisfy
\[
 mq\beta=n-k,\quad \beta=\Theta(h),\quad q=\Theta(\ln n),
 \quad k=O(\nu),\quad b=O(\ln h),
 \quad |N_H(v)|=O((\ln n)^6).
\]
The leading contribution comes from incidences between separator
vertices and groups. Each produces at most
$(q+d)\lceil\beta\rceil$ edges. Lemma~\ref{lem:alloc} therefore
bounds their total by
\begin{align*}
 (m\ln m+O(m))(q+d)\lceil\beta\rceil
 &\le(n-k)\ln m
       \bigl(1+O(1/q)+O(1/\beta)\bigr)+O(n)\\
 &\le n\ln n+O(n).
\end{align*}
Here $d/q=O(1/\ln n)$, $1/\beta=o(1/\ln n)$ and
$\ln m\le\ln n$.

The separator--part incidences cost
\[
 O((\nu\ln(\ln n)+k)\beta)=O(n\ln(\ln n)),
\]
because every set $N_X[i]$ has bounded size. An auxiliary--group
incidence produces at most $O((\ln n)^6b(q+d))$ attachment edges,
and an auxiliary--part incidence at most $O((\ln n)^6b)$.
Together, these cost
\[ O\bigl((\ln n)^6b[(q+d)m(\ln n)+\nu\ln(\ln n)+k]\bigr)
 =O(\nu(\ln n)^7\ln h)=O(n).
\]
The last step uses $\nu=O(n/(\ln n)^{10})$ and
$\ln h=O(\ln(\ln n))$.

The core contributes at most $e(H)=O(k(\ln n)^6)=O(n)$ edges.
Each index has only a bounded number of other indices at distance
at most two in $X$. Thus the edges incident to reserved vertices
within or between nearby parts cost
$O(\nu b\beta)=O(n\ln h)$. The only uncounted edges are those
in the local universal graphs. We have proved
\begin{equation}\label{eq:rec}
 s(n)\le n\ln n+O(n\ln\ln n)
                +\sum_{i=1}^{\nu}s(\beta_i-b).
\end{equation}

To bound the last sum without assuming the theorem, first use
the one-color case of Lemma~\ref{lem:colored}. It gives, for every
integer $u\ge1$, the independent estimate
\[
 s(u)=O\bigl(u\ln^2(u+1)\bigr).
\]
Inserting this estimate into \eqref{eq:rec} bounds the local sum
by $O(n(\ln h)^2)$ and proves
\[
 s(n)\le n\ln n+O\bigl(n(\ln\ln n)^2\bigr).
\]
Since $(\ln\ln n)^2=o(\ln n)$, there is an absolute constant
$c_2$ such that $s(u)\le c_2u\ln(u+1)$ for every sufficiently
large $u$. Increasing $c_2$ handles the finitely many smaller
orders as well. This is now an established uniform bound.
Applying it to the same local sum gives
\[
 \sum_{i=1}^{\nu}s(\beta_i-b)
 \le c_2\sum_{i=1}^{\nu}\beta_i\ln(\beta_i+1)
 =O(n\ln h)=O(n\ln\ln n).
\]
Equation~\eqref{eq:rec} proves the upper bound in
Theorem~\ref{main}.\hfill$\square$

\section*{Acknowledgments}
The research of He supported by Beijing Natural Science Foundation (No. QG26001) and the National Natural Science Foundation of China (No.12401445). 
The research of Salia was supported by the National Science Centre grant 2021/42/E/ST1/00193.

\section*{Statement of AI Usage}
The main construction was obtained by using of ChatGPT~6.0 Astra after extensive prompting. The proof has been checked and reformulated by the authors who take full responsibility for the content of the manuscript.

\end{document}